\documentclass[11pt,reqno]{amsart}
\usepackage[T1]{fontenc}
\usepackage{lmodern,amsmath,amssymb}
\usepackage[expansion=false]{microtype}
\usepackage[letterpaper,textwidth=6.05in,textheight=8.65in,centering]{geometry}
\usepackage[hidelinks]{hyperref}
\hypersetup{pdftitle={Interior regularity for the sigma-k-Loewner--Nirenberg problem on convex domains},pdfauthor={Wangzhe Wu}}
\numberwithin{equation}{section}
\newtheorem{theorem}{Theorem}[section]

\newtheorem{lemma}[theorem]{Lemma}
\newtheorem{proposition}[theorem]{Proposition}
\DeclareMathOperator{\tr}{tr}
\newcommand{\R}{\mathbb R}
\begin{document}
	\title[The $\sigma_k$-Loewner--Nirenberg problem on convex domains]
	{Interior regularity for the $\sigma_k$-Loewner--Nirenberg problem on convex domains}
	\author{Wangzhe Wu}
	\address[Wangzhe Wu]{School of Mathematics and Statistics, Ningbo University, Ningbo,
		Zhejiang, People's Republic of China}
	\email{wuwz18@mail.ustc.edu.cn}
	\author{Qi Zhou}
	\address[Qi Zhou]{School of Mathematics and Statistics, Lanzhou University, Lanzhou, Gansu, People's Republic of China}
	\email{zhouqi2025@lzu.edu.cn}
	
	\begin{abstract}
		Let $n\ge3$ and $2\le k\le n$. On every bounded convex domain in
		$\mathbb R^n$, we prove that the boundary blow-up viscosity solution $u$ of the
		negative-cone $\sigma_k$-Loewner--Nirenberg problem is smooth in the
		interior. The Euclidean Hessian of $h:=-u^{-2/(n-2)}$ is positive
		definite at every interior point. This solves the question proposed by  Y.Y.~Li and Nguyen.
	\end{abstract}
	\maketitle
	
	\section{Introduction}
	In our results, $\Omega\subset\R^n$ is a bounded
	open convex set, with $n\ge3$.
	For $u>0$, set
	\[
	g:=u^{4/(n-2)}|dx|^2,\qquad A^u:=g^{-1}A_g,
	\]
	where $A_g$ is the Schouten tensor of $g$. Following A.~Li and Y.Y.~Li \cite{LiLi}, we write the conformal
	Hessian $A^u$ in Euclidean coordinates as
	
	\[
	A^u
	=-\frac{2}{n-2}u^{-\frac{n+2}{n-2}}D^2u
	+\frac{2n}{(n-2)^2}u^{-\frac{2n}{n-2}}Du\otimes Du
	-\frac{2}{(n-2)^2}u^{-\frac{2n}{n-2}}|Du|^2I_n,
	\]
	where $I_n$ is the $n\times n$ identity matrix.
	Let $\sigma_j(M)$ be the $j$-th elementary symmetric function
	of $\lambda(M)$ and set
	\[
	\Gamma_k:=\{\lambda\in\R^n:\sigma_j(\lambda)>0,\ 1\le j\le k\},
	\qquad F(M):=\sigma_k(M)^{1/k},\qquad \mathcal S_k:=\tfrac12\binom nk^{1/k}.
	\]
	We take $F$ on $\{M:\lambda(M)\in\Gamma_k\}$. With
	$d(x):=\operatorname{dist}(x,\partial\Omega)$, the negative-cone
	$\sigma_k$-Loewner--Nirenberg problem is
	\begin{equation}\label{eq:equation}
		\begin{cases}
			F(-A^u)=\mathcal S_k,\quad \lambda(-A^u)\in\Gamma_k,\quad u>0
			&\text{in }\Omega,\\
			u(x)\to+\infty&\text{as }d(x)\to0 .
		\end{cases}
	\end{equation}
	Set $h:=-u^{-2/(n-2)}$. The positivity and blow-up conditions in
	\eqref{eq:equation} are equivalent to
	\begin{equation}\label{eq:h-boundary}
		\begin{cases}
			h<0&\text{in }\Omega,\\
			h=0&\text{on }\partial\Omega ,
		\end{cases}
	\end{equation}
	where $h$ is extended continuously to $\overline\Omega$.
	In terms of $h$, we have
	\[
	g=h^{-2}|dx|^2,\qquad A^u=h^2 A_g=hD^2h-\tfrac12|Dh|^2I_n.
	\]
	
	When $k=1$, \eqref{eq:equation} reduces to the classical
	Loewner--Nirenberg problem for the scalar curvature equation
	\[
	\Delta u=\frac{n(n-2)}4u^{\frac{n+2}{n-2}}.
	\]
	Loewner and Nirenberg \cite{LoN} proved that every smooth bounded
	domain admits a unique positive solution with boundary blow-up.
	This solution is smooth in the interior, and the metric
	$u^{4/(n-2)}|dx|^2$ is complete with scalar curvature $-n(n-1)$.
	Later work described how the solution depends on the boundary.
	For a $C^{2,\alpha}$ boundary,  Kichenassamy
	\cite{Kichenassamy} proved that $h=-u^{-2/(n-2)}$ belongs to
	$C^{2,\alpha}(\overline\Omega)$. Near a $C^{1,1}$ portion of the boundary, Han and Shen
	\cite{HS} proved that $d^{(n-2)/2}u=1+O(d)$.
	They also described the blow-up at corners formed by $C^{1,1}$
	faces.
	
	For $k\ge2$, Y.Y.~Li \cite{Li09} proved a comparison principle for locally Lipschitz
	viscosity solutions of degenerate conformal Hessian equations.
	Y.Y.~Li, Nguyen and Wang \cite{LNW} extended comparison to continuous
	viscosity solutions. Using this comparison principle,  Gonz\'alez, Y.Y.~Li and Nguyen \cite{GLN} proved that
	\eqref{eq:equation} has a unique positive continuous viscosity solution
	$u$ on every smooth bounded Euclidean domain. The solution is locally
	Lipschitz in $\Omega$ and satisfies $d^{(n-2)/2}u\to1$ as $d\to0$.
	On compact Riemannian manifolds with smooth boundary,
	Duncan and Nguyen proved existence for $k\le n/2$ in \cite{DN, DNcritical}.
	
	The case when $\Omega$ is a round annulus shows why interior regularity is a separate
	issue for $k\ge2$. On the annulus $\{a<|x|<b\}$, uniqueness and rotational invariance
	imply that the viscosity solution is radial. Chang, Han and Yang \cite{CHY} showed that  a radial
	solution that blows up at both boundary spheres cannot be $C^2$
	throughout the annulus. Furthermore
	Y.Y.~Li and Nguyen \cite{LN} proved that on $\{a<|x|<b\}$,
	the solution is smooth on $\{a<|x|<\sqrt{ab}\}$ and $\{\sqrt{ab}<|x|<b\}$ separately, but its radial derivative jumps across $|x|=\sqrt{ab}$. Later, for any smooth bounded
	domain, Y.Y.~Li, Nguyen and Xiong
	\cite{LNX} showed that the solution is smooth when it is near the boundary; if the boundary
	is disconnected, then $u\notin C^1(\Omega)$. For $k>n/2$, J.~Wu
	\cite{Wu} proved that on any smooth bounded Euclidean
	domain the solution is smooth outside a relatively closed set of
	measure zero.

	Interior smoothness is known for sufficiently small smooth
	perturbations of a ball. Pulling the Euclidean metric back to the
	ball allows one to apply the deformation theorem of Mazzeo and
	Pacard \cite[Theorem~1]{MP} at the hyperbolic metric. The resulting
	smooth solution of \eqref{eq:equation} agrees with the viscosity
	solution by uniqueness.
	
	Y.Y.~Li and Nguyen \cite[Question~1.2]{LN} asked whether the solution
	is smooth  throughout every bounded smooth strictly convex domain.
	Here we give the answer affirmatively.
	
	\begin{theorem}\label{thm:main}
		Let $2\le k\le n$. Problem \eqref{eq:equation} has a unique
		viscosity solution $u$. The corresponding $h$ is continuous on
		$\overline\Omega$, and
		\[
		u,h\in C^\infty(\Omega),\qquad D^2h(x)>0\quad(x\in\Omega).
		\]
		
	\end{theorem}
	
	Theorem~\ref{thm:main} replaces the assumptions
	of smoothness and strict convexity by convexity of $\Omega$ alone.
	Even when $\partial\Omega$ has flat faces or corners,
	the solution is smooth and $D^2h(x)>0$ throughout $\Omega$. For the constant complex Monge--Amp\`ere equation with zero boundary condition, B{\l}ocki
\cite{Blocki00} proved interior smoothness on bounded
convex domains without assuming boundary regularity.

	To prove the strict convexity of $h$ in Theorem~\ref{thm:main},
	we first establish the convexity of $h$ and then rule out
	zero eigenvalues of its Hessian. This idea comes from the traditional constant
	rank theorems.
	Under suitable structural conditions, Caffarelli, Guan and Ma
	\cite{CGM} and Bian and Guan \cite{BG} established constant
	rank theorems for the Hessian of smooth convex solutions.
	Bian, Guan, Ma and Xu \cite{BGMX} proved a constant rank theorem for
	the second fundamental form of convex level hypersurfaces.
	Ma and Xu \cite{MX} proved strict convexity of $-\sqrt{-w}$ for the
	$2$-Hessian torsion problem in dimension three, Zhang and Zhou \cite{ZZ23} subsequently obtained the same result for the special Lagrangian equation in dimension two, and Chen, Jia and
	Xiong \cite{CJX} later established strict power convexity to a broader class of planar
	fully nonlinear equations. J.~Li, Ma, Qiu and Salani \cite{LMQS} extended the results of
	\cite{MX} to higher dimensions and proved strict log-concavity of the
	positive first $2$-Hessian eigenfunction. Chen, J.~Li and Ma \cite{CLM} proved strict real log-concavity
for the first complex $2$-Hessian eigenvalue problem.
For the complex Monge--Amp\`ere equation in $\mathbb C^2$,
Zhang and Zhou established power convexity \cite{ZZ26a}
and strict real log-concavity of the first eigenfunction
\cite{ZZ26b}.
	In our proof, we apply the Bian--Guan theorem on $\{Dh\ne0\}$,
	after establishing smoothness there.

	\subsection*{Outline of the proof}
	
	In Section~\ref{sec:concavity}, we prove existence and uniqueness by the maximal solution and comparison
	principle of Gonz\'alez, Y.Y.~Li and Nguyen \cite{GLN}. Following the idea of Alvarez, Lasry and Lions \cite{ALL} and
	Salani \cite{Salani}, we show that the lower convex envelope $H$ of $h$
	is a supersolution. Comparison then gives  $H = h$. So
	$h$ is convex.
	
	In Section~\ref{sec:estimates}, we prove that $h$ is $C^1$ and that,
	wherever $Dh\ne0$, it is smooth with positive definite Hessian.
	The nonzero gradient gives a local Hessian bound, which makes the
	equation uniformly elliptic there. Interior regularity then gives
	smoothness. The constant rank theorem of Bian and Guan \cite{BG}
	allows us to deduce positive definiteness throughout $\{Dh\ne0\}$.
	
	In Section~\ref{sec:critical}, we treat the points where $Dh=0$. We use a M\"obius transformation to get $h_t$.
	This M\"obius transformation preserves the equation and makes  $D h_t$ nonzero at the chosen point. Using $D^2h>0$ on $\{Dh\ne0\}$, we apply the convex-envelope
	argument again to prove that $h_t$ is convex. The regularity result of
	Section~\ref{sec:estimates} now applies, and $h_t$ is smooth and $D^2 h_t \ge 0$ at this point. Transforming back gives the desired result.

	\section{Convexity of the transformed solution $h$}\label{sec:concavity}
	To state the viscosity inequalities, we extend $F$ to all
	real symmetric matrices:
	\[
	F_0(M):=
	\begin{cases}
		F(M),&\lambda(M)\in\Gamma_k,\\
		0,&\lambda(M)\notin\Gamma_k.
	\end{cases}
	\]
	Since $\sigma_k=0$ on $\partial\Gamma_k$, $F_0$ is continuous.
	Also $M\le N$ implies $F_0(M)\le F_0(N)$.
	
	\subsection{Viscosity solutions}\label{sec:viscosity}
	In this paper, a lower test at $x$ means a function $\phi \in C^2$ which
	satisfies $\phi(x)=h(x)$  and $\phi\le h$ near $x$. And $x$ is called the  contact point.  An upper test
	satisfies the reverse inequality near $x$. The supersolution condition is
	\begin{equation}\label{env:lower-test}
		F_0\bigl(\tfrac12|D\phi|^2I_n -\phi D^2\phi\bigr)(x)\le \mathcal S_k
		\qquad\text{for every lower test and every } x \in \Omega.
	\end{equation}
	The subsolution condition reverses the inequality in
	\eqref{env:lower-test} for every upper test. A viscosity solution $h$ satisfies both conditions.
	For the full problem \eqref{eq:equation}, we also require \eqref{eq:h-boundary} with
	$h\in C(\overline\Omega)$.
	By continuity, \eqref{env:lower-test} also holds when $(x,p,X)$
	is a limit of the corresponding data of lower tests.
	
	The map $s\mapsto(-s)^{-(n-2)/2}$ is smooth and strictly increasing
	for $s<0$. It preserves the type of contact. Near the contact point,
	$\phi<0$. The corresponding test for $u$ is $u_\phi$, where
	\[
	u_\phi:=(-\phi)^{-(n-2)/2},\qquad
	-A^{u_\phi}(x)=\tfrac12|D\phi(x)|^2I_n+(-\phi(x))D^2\phi(x).
	\]
	This gives the viscosity
	conditions for $u$ in \cite{GLN,LN}.
	
	\subsection{A differential inequality for the convex envelope}
	Let $h\in C(\overline\Omega)$ satisfy $h<0$ in $\Omega$.
	Its lower convex envelope $H$ is the largest convex function
	on $\overline\Omega$ satisfying $H\le h$.
	To transfer the lower test inequality from $h$ to $H$, we first
	describe the contact points used in the argument.
	
	For each $x\in\Omega$, the value $H(x)$ is the infimum of
	$\sum_i\alpha_i h(x_i)$ over all finite convex combinations
	of points $x_i\in\overline\Omega$ satisfying
	$\sum_i\alpha_i x_i=x$.
	This infimum is attained
	\cite[Corollary~2.30 and Proposition~2.31]{RW}; see also
	\cite[Corollaries~17.1.5 and~17.2.1]{Rockafellar}.
	After omitting zero weights, we obtain
	\begin{equation}\label{env:combination}
		x=\sum_i\alpha_i x_i,\qquad
		H(x)=\sum_i\alpha_i h(x_i),\qquad
		\alpha_i>0,\quad \sum_i\alpha_i=1,\quad
		x_i\in\overline\Omega .
	\end{equation}
	An affine support function $\ell$ for $H$ at $x\in\Omega$ exists by
	\cite[Theorem~8.13]{RW}; see also
	\cite[Theorem~23.4]{Rockafellar}. Then
	$\ell(y)\le H(y)\le h(y)$ for every $y\in\overline\Omega$.
	For every such support,
	\[
	0=H(x)-\ell(x)=\sum_i\alpha_i\bigl(h(x_i)-\ell(x_i)\bigr).
	\]
	All terms are nonnegative, so $\ell(x_i)=H(x_i)=h(x_i)$ for each $i$.
	
	We use the following reduction to lower tests with nonnegative Hessian
	\cite[Lemma~3]{ALL}; see also \cite[\S3.1]{Imbert}.
	
	\begin{lemma}\label{lem:convex-tests}
		Let $w:\Omega\to\R$ be convex.
		Let $G(x,p,X)$ be continuous for $x\in\Omega$, $p\in\R^n$,
		and real symmetric $n\times n$ matrices $X$. Suppose that
		\[
		X\le Y\quad\Longrightarrow\quad G(x,p,X)\le G(x,p,Y).
		\]
		Assume that, for every $x\in\Omega$ and every lower test
		$\phi$ of $w$ at $x$ with $D^2\phi(x)\ge0$, we have
		\[
		G(x,D\phi(x),D^2\phi(x))\le0.
		\]
		Then the same inequality holds for every $x\in\Omega$
		and every lower test $\phi$ of $w$ at $x$.
	\end{lemma}
	
	We use the following minimum form of the theorem of sums.
	\begin{lemma}[Theorem of sums]\label{lem:sums}
		Let $f_1,\ldots,f_m\in C(\Omega)$, and let $\Phi$ be $C^2$
		near $(x_1,\ldots,x_m)\in\Omega^m$. Suppose that
		\[
		\sum_{i=1}^m f_i(y_i)-\Phi(y_1,\ldots,y_m)
		\]
		has a local minimum at $(x_1,\ldots,x_m)$. Set
		$A:=D^2\Phi(x_1,\ldots,x_m)$. For every $s>0$, there are
		symmetric matrices $X_1,\ldots,X_m$ such that
		\[
		A-sA^2\le\operatorname{diag}(X_1,\ldots,X_m)
		\le\left(\frac1s+\|A\|\right)I_{mn},
		\]
		where $I_{mn}$ is the $mn\times mn$ identity matrix.
		For each $i$, there are lower tests $\phi_{i,j}$ of $f_i$
		at $x_{i,j}$ with
		\[
		x_{i,j}\to x_i,\qquad
		D\phi_{i,j}(x_{i,j})\to D_i\Phi(x_1,\ldots,x_m),\qquad
		D^2\phi_{i,j}(x_{i,j})\to X_i.
		\]
	\end{lemma}
	\begin{proof}
		Apply \cite[Theorem~3.2]{CIL} to $-f_i$ and $-\Phi$.
	\end{proof}
	
	For $A>0$, the dual function
	\begin{equation}\label{eq:inverse-concavity}
		F_*(A):=\frac{1}{F(A^{-1})}
		=\left(\frac{\sigma_n(A)}{\sigma_{n-k}(A)}\right)^{1/k},
		\qquad \sigma_0:=1,
	\end{equation}
	is increasing and concave
	\cite[\S2.2, Lemma~2.3 and the example following it]{AW};
	see also \cite[Sections~2 and~5]{Andrews} for proofs of these
	properties for symmetric curvature functions.
	\begin{lemma}\label{lem:envelope}
		Let $H$ be the lower convex envelope of $h$. Assume $H\in C(\overline\Omega)$ and that
		for each $x\in\Omega$ the vertices in \eqref{env:combination} can be
		chosen so that
		\[
		x_i\in\Omega\quad\text{or}\quad h(x_i)=0.
		\]
		If $h$ is a viscosity supersolution of the transformed equation
		in $\Omega$, then $H$ is also a viscosity supersolution.
	\end{lemma}
	\begin{proof}
		Take a lower test $\phi$ for $H$ at $x$ with $p:=D\phi(x)$ and
		$X:=D^2\phi(x)\ge0$. Choose \eqref{env:combination} as above and
		relabel so that $x_i\in\Omega$ for $i\le m$ and $h(x_i)=0$ for $i>m$.
		Since $H(x)\le h <0$ in $\Omega$, we have $m\ge1$. Keep the boundary vertices fixed and set
		\[
		\Phi(y_1,\ldots,y_m)
		:=\phi\left(\sum_{i\le m}\alpha_i y_i+
		\sum_{i>m}\alpha_i x_i\right).
		\]
		Near $(x_i)_{i\le m}$,
		\[
		\sum_{i\le m}\alpha_i h(y_i)-\Phi(y_1,\ldots,y_m)\ge0,
		\]
		with equality at $(x_i)_{i\le m}$. At this point,
		\[
		D_i\Phi=\alpha_i p,\qquad
		A:=D^2\Phi=(\alpha_i\alpha_jX)_{i,j\le m}.
		\]
		Here $D_i\Phi$ is the $i$-th $n$-dimensional block of $D\Phi$,
		and $A$ is an $mn\times mn$ symmetric block matrix whose
		$(i,j)$-block is the $n\times n$ matrix $\alpha_i\alpha_jX$.
		Apply Lemma~\ref{lem:sums} to $f_i=\alpha_i h$ and $\Phi$.
		We obtain
		matrices $X_i$ and lower tests $\alpha_i \phi_{i,j}$ of $\alpha_i h$ at $x_{i,j}$  such that
		\begin{equation}\label{eq:sums-limits}
			x_{i,j}\to x_i,\qquad
			\alpha_i D\phi_{i,j}(x_{i,j})\to  \alpha_i p,\qquad
			\alpha_i D^2\phi_{i,j}(x_{i,j})\to \alpha_i X_i,
		\end{equation}
		and
		\begin{align}\label{11301125}
			\operatorname{diag}(\alpha_1X_1,\ldots,\alpha_mX_m)\ge A-sA^2.
		\end{align}
		For $0<s<(1+\|X\|)^{-1}$, set $X_s:=X-sX^2\ge0$.
		Since
		\[
		(A^2)_{ij}
		=\alpha_i\alpha_j\left(\sum_{\ell\le m}\alpha_\ell^2\right)X^2,
		\qquad \sum_{\ell\le m}\alpha_\ell^2\le1,
		\]
		we have 
		\begin{align}\label{11301126}
			A-sA^2\ge(\alpha_i\alpha_jX_s)_{i,j\le m}.
		\end{align}
		Thus combining \eqref{11301125} and \eqref{11301126}, we get
		\begin{equation}\label{env:quadratic-bound}
			\sum_{i\le m}\alpha_i z_i^TX_i z_i
			\ge\left(\sum_{i\le m}\alpha_i z_i\right)^T
			X_s\left(\sum_{i\le m}\alpha_i z_i\right)
			\qquad(z_i\in\R^n).
		\end{equation}
		Taking only one $z_i\ne0$ gives
		\begin{align}\label{11301134}
			X_i\ge\alpha_iX_s\ge0, \text{ for any } 1 \le i \le m
		\end{align}

		In the rest of the proof, sums and maximums are over $i\le m$.
		Fix $s$, write 
		\[
		h_i:=h(x_i) < 0,
		\]
		and set
		\[
		\beta_i:=\frac{\alpha_i h_i}{H(x)}>0,\qquad \sum_i\beta_i=1.
		\]
		By \eqref{11301134}, for any $c>0$, the matrices
		\begin{align}\label{11301301}
			M_i:=cI_n-h_iX_i,\qquad M:=cI_n-H(x)X_s
		\end{align}
		are positive definite. If 
		\[
		\sum_i\beta_i z_i=z,
		\]
		then
		\[
		\sum_i\alpha_i \frac{h_i}{H(x)}z_i=z,
		\]
		and by Cauchy-Schwarz inequality
		\[
		\sum_i\beta_i|z_i|^2 \geq |z|^2.
		\]
		By \eqref{env:quadratic-bound}, we replace $z_i$ by $\frac{h_i}{H(x)}z_i$ 
		\begin{equation}\label{11301253}
			\begin{aligned}
				\sum_i\beta_i z_i^TM_i z_i
				&=c\sum_i\beta_i|z_i|^2
				-H(x)\sum_i\alpha_i
				\left(\frac{h_i}{H(x)}z_i\right)^T
				X_i\left(\frac{h_i}{H(x)}z_i\right)\\
				&\ge c|z|^2-H(x)z^TX_sz=z^TMz.
			\end{aligned}
		\end{equation}
		For fixed $z\in\R^n$, set
		\[
		\xi:=\left(\sum_i\beta_iM_i^{-1}\right)^{-1}z,
		\qquad
		\sum_i\beta_iM_i^{-1}\xi=z.
		\]
		For any vectors $z_i \in\R^n$ satisfying $\sum_i\beta_i z_i=z$,
		we have
		\[
		\begin{aligned}
			0
			&\le
			\sum_i\beta_i
			(z_i-M_i^{-1}\xi)^TM_i(z_i-M_i^{-1}\xi)\\
			&=\sum_i\beta_i z_i^TM_i z_i
			-2\xi^T\sum_i\beta_i z_i
			+\xi^T\left(\sum_i\beta_iM_i^{-1}\right)\xi\\
			&=\sum_i\beta_i z_i^TM_i z_i-z^T\xi.
		\end{aligned}
		\]
		Hence $\sum_i\beta_i z_i^TM_i z_i\ge z^T\xi$.
		Equality holds if and only if $z_i=M_i^{-1}\xi$ for every $i$.
		Therefore,
		\[
		\min_{\sum_i\beta_i z_i=z}
		\sum_i\beta_i z_i^TM_i z_i
		=z^T\xi
		=z^T\left(\sum_i\beta_iM_i^{-1}\right)^{-1}z.
		\]
		Combining this identity with \eqref{11301253},
		and using that $z$ is arbitrary, gives
		\begin{equation}\label{env:weights}
			M\le\left(\sum_i\beta_iM_i^{-1}\right)^{-1}.
		\end{equation}
		By \eqref{eq:inverse-concavity} and \eqref{env:weights},
		\begin{align}\label{12040953}
			\frac1{F(M)} = F_*(M^{-1})
			\ge F_*\!\left(\sum_i\beta_iM_i^{-1}\right)
			\ge \sum_i \beta_iF_*(M_i^{-1})
			\ge\frac1{\max_i F(M_i)}.
		\end{align}
		Since $M$ and $M_i$ defined in \eqref{11301301} are positive definite matrices, by the definition of $F_0$,  \eqref{12040953} gives
		\begin{align}\label{11301429}
			F_0(cI_n-H(x)X_s)
			\le\max_iF_0(cI_n-h_iX_i)
			\qquad(c>0).
		\end{align}
		By continuity of $F_0$, the same inequality holds at $c=0$.
		We may therefore set $c:=|p|^2/2$, including the case $p=0$.
		
		Since $\phi_{i,j}$ is a lower test of $h$ at $x_{i,j}$,
		we have $\phi_{i,j}(x_{i,j})=h(x_{i,j})$, and
		\eqref{env:lower-test} gives
		\[
		F_0\left(
		\frac12|D\phi_{i,j}(x_{i,j})|^2I_n
		-h(x_{i,j})D^2\phi_{i,j}(x_{i,j})
		\right)\le \mathcal S_k.
		\]
		Letting $j\to\infty$, and using \eqref{eq:sums-limits}
		and the continuity of $h$ and $F_0$, we obtain
		\[
		F_0(cI_n-h_iX_i)\le \mathcal S_k
		\qquad\text{for every }i.
		\]
		Consequently, by \eqref{11301429}
		\begin{align}\label{env:envelope-bound-s}
			F_0(cI_n-H(x)X_s)
			\le\max_iF_0(cI_n-h_iX_i)\le \mathcal S_k.
		\end{align}
		This estimate holds for every sufficiently small $s>0$.
		Since $X_s=X-sX^2\to X$, letting $s\downarrow0$ in
		\eqref{env:envelope-bound-s} gives
		\[
		F_0(cI_n-H(x)X)\le \mathcal S_k.
		\]
		
		Thus we have proved the required inequality for every lower
		test $\phi$ of $H$ with $D^2 \phi \ge 0$. To remove this restriction,
		consider
		\[
		G(x,p,Y)
		:=F_0\left(\frac12|p|^2I_n-H(x)Y\right)-\mathcal S_k.
		\]
		This operator is continuous and increasing in $Y$, since
		$H<0$ and $F_0$ is continuous and increasing in the matrix.
		Applying Lemma~\ref{lem:convex-tests}
		proves \eqref{env:lower-test} for all lower tests of $H$.
	\end{proof}
	
	\subsection{Existence, uniqueness and convexity}\label{sec:convexity}
	\smallskip\noindent
	\textit{Step 1. Existence.}
	Applied to $F/\mathcal S_k$, \cite[Section~4 and Corollary~4.3]{GLN}
	gives a maximal positive viscosity solution
	$u\in C^{0,1}_{\mathrm{loc}}(\Omega)$ of the interior equation in
	\eqref{eq:equation}. Here maximality means that every other positive
	viscosity solution of this interior equation is at most $u$.
	This construction does not require a smooth boundary.
	
	We first check the boundary condition. For $q\in\partial\Omega$,
	let $\Pi$ be a supporting hyperplane for $\partial\Omega$ at $q$, and let $t$ be the affine
	function that is positive in $\Omega$, vanishes on $\Pi$, and satisfies
	$|Dt|=1$. Since
	\[
	-A^{t^{-(n-2)/2}}=\tfrac12I_n,\qquad F(\tfrac12I_n)=\mathcal S_k,
	\]
	the function $t^{-(n-2)/2}$ solves the interior equation.
	Maximality gives
	\[
	t^{-(n-2)/2}\le u,\qquad
	0<-h(x)\le t(x)\quad(x\in\Omega).
	\]
	Taking the infimum over all supporting-plane distances gives
	\begin{equation}\label{eq:dist}
		-d\le h<0\quad\text{in }\Omega.
	\end{equation}
	Thus $h$ extends continuously to $\overline\Omega$ with zero boundary
	values. In particular, $u\to\infty$ as $d\to0$, so $u$ solves the full
	problem \eqref{eq:equation}.
	
	\smallskip\noindent
	\textit{Step 2. Uniqueness.}
	We compare $u$ with any positive continuous viscosity
	supersolution $w$ of \eqref{eq:equation} such that
	$w\to\infty$ as $d\to0$. After a translation, assume $0\in\Omega$.
	For $s>1$, set
	\[
	u_s(x):=s^{-(n-2)/2}u(x/s),\qquad
	-u_s(x)^{-2/(n-2)}=s h(x/s),\qquad A^{u_s}(x)=A^u(x/s).
	\]
	Applying the scaling identity to test functions gives
	\[
	F(-A^{u_s})=\mathcal S_k,\qquad
	\lambda(-A^{u_s})\in\Gamma_k,\qquad
	u_s>0
	\quad\text{in }s\Omega
	\]
	in the viscosity sense.
	
	Fix $s>1$. Since $\Omega$ is convex and $0\in\Omega$, we have
	$\overline\Omega\Subset s\Omega$. Thus $u_s$ is bounded on
	$\overline\Omega$. Since $w\to+\infty$ as $d\to0$, it follows that
	\[
	\{u_s>w\}\Subset\Omega.
	\]
	If this set is nonempty, let $D$ be one of its connected components.
	By continuity, $u_s=w$ on $\partial D$. The comparison principle
	\cite[Proposition~2.2]{GLN} gives $u_s\le w$ in $D$, a contradiction.
	Hence $u_s\le w$ in $\Omega$. Letting $s\downarrow1$, we obtain
	\begin{equation}\label{eq:blowup-comparison}
		u(x)=\lim_{s\downarrow1}s^{-(n-2)/2}u(x/s)\le w(x)
		\qquad(x\in\Omega).
	\end{equation}
	If $w$ is also a solution, maximality gives
	$w\le u$ in $\Omega$. Thus $w=u$.
	
	\smallskip\noindent
	\textit{Step 3. Convexity of $h$.}
	Let $H$ be the lower convex envelope of $h$. By step 1,  $d$ is the infimum over all supporting-plane distances.
	So $-d$ is a supremum of affine functions and it is convex.
	Thus \eqref{eq:dist} and the definition of $H$ give
	\begin{equation}\label{env:boundary-bounds}
		-d\le H\le h<0\quad\text{in }\Omega,\qquad
		H=h=0\quad\text{on }\partial\Omega.
	\end{equation}
	In particular, $H\in C(\overline\Omega)$.  Lemma~\ref{lem:envelope}
	therefore shows that $H$ satisfies the lower-test inequality
	\eqref{env:lower-test}. Hence $(-H)^{-(n-2)/2}$ is a viscosity
	supersolution of the equation for $u$ and blows up at the boundary.
	By step 2 and $H\le h$,
	\[
	u\le(-H)^{-(n-2)/2}\le(-h)^{-(n-2)/2}=u.
	\]
	Thus $H=h$ and $h$ is convex.
	
	\section{Regularity away from the critical set}\label{sec:estimates}
	
	\subsection{A Hessian bound where the gradient is nonzero}
	
	\begin{proposition}[Interior regularity]\label{prop:interior}
		Let $u$ be a viscosity solution of 
		\begin{align}\label{12021251}
			F(-A^u)=\mathcal S_k,\quad \lambda(-A^u)\in\Gamma_k,\quad u>0
			&\text{ in }\Omega,
		\end{align}
		in the sense of Section~\ref{sec:viscosity}. And assume that $h=-u^{-2/(n-2)}$ is convex. Then
		\[
		h\in C^1(\Omega),\qquad h\in C^\infty(\{x\in\Omega:Dh(x)\ne0\}).
		\]
	\end{proposition}
	
	\begin{proof}
		Firstly, we will introduce an estimate based on the lower test.  If  $\phi$ is  a lower test at $x$ with $p:=D\phi(x)\ne0$ and
		$X:=D^2\phi(x)\ge0$, put $c:=|p|^2/2$ and let $e$ be a unit
		eigenvector for $\lambda:=\lambda_{\max}(X)$. Since
		$X\ge\lambda e\otimes e$, \eqref{env:lower-test} gives
		\begin{equation}\label{eq:rankone-test}
			\begin{aligned}
				\mathcal S_k^k&\ge\sigma_k(cI_n-h(x)X)\\
				&\ge\sigma_k(cI_n-h(x)\lambda e\otimes e)\\
				&=\binom nkc^k+
				\binom{n-1}{k-1}c^{k-1}(-h(x))\lambda.
			\end{aligned}
		\end{equation}
		Therefore
		\begin{equation}\label{eq:Hessian-bound}
			\lambda_{\max}(X)\le
			\frac{n}{2k}\frac{1-|p|^{2k}}{(-h(x))|p|^{2k-2}}.
		\end{equation}

		For $x\in\Omega$, let
		\[
		\partial h(x):=
		\left\{p\in\R^n:
		h(y)\ge h(x)+p\cdot(y-x)
		\quad\text{for all }y\in\Omega\right\}
		\]
		be the subdifferential of $h$ at $x$.
		Since $h$ is convex, $\partial h(x)$ is nonempty and convex.
		If $\partial h(x)$ has two distinct points, it contains a segment
		with endpoints $p\pm be$, where $p\ne0$, $b>0$ and $|e|=1$.
		For any $L>0$ and small $z$ with $|z| \le 2b/L$, the two supports give
		\begin{align}
			h(x+z)-h(x)-p\cdot z\ge b|e\cdot z|
			\ge\frac L2(e\cdot z)^2.
		\end{align}
		Thus
		\[
		\phi_L(x+z):=h(x)+p\cdot z+\frac L2(e\cdot z)^2
		\]
		is a lower test of $h$ at $x$, with
		\[
		D\phi_L(x)=p\ne0,\qquad
		D^2\phi_L(x)=Le\otimes e,\qquad
		\lambda_{\max}(D^2\phi_L(x))=L.
		\]
		By \eqref{eq:Hessian-bound},
		\[
		L\le
		\frac{n}{2k}
		\frac{1-|p|^{2k}}{(-h(x))|p|^{2k-2}}.
		\]
		The right-hand side is independent of $L$, a contradiction
		as $L\to\infty$. Hence $\partial h(x)$ consists of exactly
		one vector at every $x\in\Omega$.
		By \cite[Theorem~25.1 and Corollary~25.5.1]{Rockafellar},
		the convex function $h$ belongs to $C^1(\Omega)$.

		Set $U:=\{Dh\ne0\}$ and take a ball $B\Subset U$. Every lower test
		at $x\in B$ has gradient $Dh(x)$. Since $-h$ and $|Dh|$ have positive
		lower bounds on $\overline B$, \eqref{eq:Hessian-bound} gives
		\begin{align}
			\lambda_{\max}(X)\le C
		\end{align}
		for every such test $\phi$ with $X = D^2 \phi\ge0$.
		Apply Lemma~\ref{lem:convex-tests} to $G(X):=\lambda_{\max}(X)-C$.
		Every lower test $\phi$ now satisfies
		\begin{align}
			D^2\phi\le CI_n.
		\end{align}
		The viscosity
		criterion for concavity \cite[Lemma~1]{ALL} gives
		\[
		h-\frac C2|x|^2\ \text{is concave on }B.
		\]
		Since $h$ is also convex, we get
		\[
		0\le h(y)-h(x)-Dh(x)\cdot(y-x)
		\le\frac C2|y-x|^2,
		\qquad x,y\in B.
		\]
		So $Dh$ is Lipschitz on $B$.
		As $B\Subset U$ is arbitrary, we conclude that
		$h\in C^{1,1}_{\mathrm{loc}}(U)$.

		Set $\mu:=|Dh|^2/(-2h)$. The preceding $C^{1,1}$ bound and
		convexity give $0\le D^2h\le CI_n$ almost everywhere on $B$.
		Since $\inf_B\mu>0$, we have
		\begin{align}\label{12021300}
			0<(\inf_B\mu)I_n\le D^2h+\mu I_n\le(C+\sup_B\mu)I_n
			\quad\text{a.e. on }B.
		\end{align}
		At almost every $x\in B$, $h$ has a second-order Taylor polynomial $P_x(z)$.
		Using the tests 
		\[
		P_x(z) \pm \varepsilon|z-x|^2
		\]
		and  letting $\varepsilon\downarrow0$, this gives $F(D^2h+\mu I_n)=\mathcal S_k/(-h)$
		at $x$. Define
		\[
		K:=\left\{A\in\mathbb{R}^{n\times n}:
		A^T=A,\quad
		(\inf_B\mu)I_n\le A\le (C+\sup_B\mu)I_n
		\right\}.
		\]
		By \eqref{12021300}, $D^2h(x)+\mu(x)I_n\in K$ for almost every $x\in B$. By concavity and degree-one homogeneity
		of $F$, the equation takes the form
		\begin{equation}\label{eq:uniform-ellipticity}
			\min_{A\in K}\tr \Bigl(DF(A)(D^2h+\mu(x)I_n)\Bigr)
			=\frac{\mathcal S_k}{-h(x)}\qquad\text{a.e. on }B.
		\end{equation}
		Write $\Phi(M,x)$ for the left-hand side of
		\eqref{eq:uniform-ellipticity}:
		\[
		\Phi(M,x) :=  \min_{A\in K}\tr \Bigl(DF(A)(M+\mu(x)I_n)\Bigr)
		\]
		By \eqref{12021300}, the eigenvalues of $DF(A)$ are bounded above and away from zero
		uniformly for $A\in K$. Hence $\Phi$ is concave and uniformly
		elliptic in $M$. For every symmetric matrix $M$ and all $x,y\in B$,
		\[
		|\Phi(M,x)-\Phi(M,y)|
		\le \left(\max_{A\in K}\tr DF(A)\right)|\mu(x)-\mu(y)|.
		\]
		Since $\mu$ is Lipschitz on $B$, so is $\Phi(M,\cdot)$, with a
		Lipschitz bound independent of $M$. The right-hand side of
		\eqref{eq:uniform-ellipticity} is also Lipschitz on $B$.
		As $h\in C^{1,1}(B)$, \eqref{eq:uniform-ellipticity} also holds in the
		viscosity sense \cite[Lemma~2.5]{CCKS}. The interior Evans--Krylov
		estimate with variable coefficients \cite[Theorems~6.6 and~8.1]{CC}
		now gives $h\in C^{2,\alpha}_{\mathrm{loc}}(B)$ for some $\alpha\in(0,1)$.
		The original equation then holds classically. Since $F$ is smooth on
		the positive definite cone, Schauder estimates \cite[Lemma~17.16]{GT}
		give $h\in C^\infty(B)$.
		Since $B\Subset U$ is arbitrary, we conclude that
		\begin{equation}\label{eq:shifted-Hessian}
			h\in C^\infty(U),\qquad
			F(D^2h+\mu I_n)=\frac{\mathcal S_k}{-h}\quad\text{on }U.
		\end{equation}
	\end{proof}
	
	\subsection{Positive definiteness away from the critical set}\label{sec:rank}
	
	We first recall the following local form of the constant rank
	theorem of Bian and Guan \cite[Theorem~1.1]{BG};
	see also \cite[Theorem~1.1 and Section~2]{SW}.
	
	\begin{lemma}[Bian--Guan constant rank theorem]
		\label{lem:constant-rank}
		Let $B\subset\R^n$ be a ball and let $v\in C^3(B)$ be convex.
		Suppose that
		\[
		\mathcal F(D^2v,Dv,v)=0\qquad\text{in }B,
		\]
		where $\mathcal F(M,p,r)$ is of class $C^{2,1}$ on an open
		set containing
		\[
		\{(D^2v(x),Dv(x),v(x)):x\in B\}.
		\]
		Here $M$ is a real symmetric $n\times n$ matrix,
		$p\in\R^n$ and $r\in\R$.
		Assume that
		\[
		\left(
		\frac{\partial\mathcal F}{\partial M_{ij}}
		(D^2v,Dv,v)
		\right)_{i,j=1}^n>0
		\qquad\text{in }B.
		\]
		Suppose also that, for each fixed $p$, the map
		\[
		(A,r)\longmapsto\mathcal F(A^{-1},p,r)
		\]
		is locally convex on its domain with $A$ a positive definite
		real symmetric $n\times n$ matrix.
		Then $D^2v$ has constant rank in $B$.
	\end{lemma}
	
	For the solution $h$ from Section~\ref{sec:convexity}, now we will prove that
	\begin{equation}\label{eq:pd}
		D^2h>0\qquad\text{on }U:=\{Dh\ne0\}.
	\end{equation}
	By Proposition~\ref{prop:interior}, $h$ is smooth on $U$. Write
	\eqref{eq:shifted-Hessian} as $\mathcal F(D^2h,Dh,h)=0$, where
	\[
	\mathcal F(M,p,r):=-\frac r{\mathcal S_k}-\frac{1}{F(M-(c/r)I_n)},
	\qquad c:=\tfrac12|p|^2.
	\]
	Near the solution data on $U$, we have $r<0$ and $M-(c/r)I_n>0$,
	since $D^2h\ge0$ and $Dh\ne0$. Thus $\mathcal F$ is smooth and
	\[
	D_M\mathcal F(M,p,r)
	=\frac{DF(M-(c/r)I_n)}{F(M-(c/r)I_n)^2}>0.
	\]
	For each fixed $c>0$, we claim that the map
	\begin{equation}\label{eq:joint-concavity}
		(A,r)\longmapsto \frac{1}{F(A^{-1}-(c/r)I_n)} = F_*\left(\bigl(A^{-1}-(c/r)I_n\bigr)^{-1} \right)
		\qquad(A>0,\ r<0)
	\end{equation}
	is concave. Indeed,
	\[
	z^T\bigl(A^{-1}-(c/r)I_n\bigr)^{-1}z
	=\min_{z_1+z_2=z}\Bigl(z_1^TAz_1-\frac{r}{c}|z_2|^2\Bigr).
	\]
	For each fixed $z\in\R^n$, the right-hand side is an infimum
	of affine functions of $(A,r)$ and is therefore concave.
	Since this holds for every $z$, the matrix-valued map
	\[
	(A,r)\longmapsto\bigl(A^{-1}-(c/r)I_n\bigr)^{-1}
	\]
	is concave in the matrix order.
	The monotonicity and concavity of $F_*$ then show that the map defined in 
	\eqref{eq:joint-concavity} is concave.

	Applying Lemma~\ref{lem:constant-rank} on each ball
	$B\Subset U$, we conclude that $D^2h$ has locally constant
	rank on $U$.
	Now it remains
	to show that $U$ is connected and contains a point where
	$D^2h$ is positive definite.
	
	\smallskip\noindent
	\textit{Connectedness of $U$.}
	Fix a minimizer $x_*\in\Omega$, which exists by
	\eqref{eq:h-boundary}. Since $h$ is convex and $C^1$,
	\[
	U=\{h>\min_\Omega h\}.
	\]
	For any $x,y\in U$, we will prove that they are path connected. Choose $a < 0$ such that
	\[
	\max\{h(x),h(y)\}<a.
	\]
	The set $\{h\le a\}\Subset\Omega$ is a convex body and $x_* \in \{h\le a\}$. Its boundary $\{h=a\}$ is path connected,
	since $n\ge2$.
	
	Let $x_a,y_a\in\{h=a\}$ be the intersections of this boundary
	with the rays from $x_*$ through $x$ and $y$, respectively.
	By convexity, $h$ is nondecreasing along each ray from $x_*$.
	Consequently,
	\[
	\begin{aligned}
		h&\ge h(x)>\min_\Omega h &&\text{on }[x,x_a],\\
		h&\ge h(y)>\min_\Omega h &&\text{on }[y,y_a].
	\end{aligned}
	\]
	Thus both segments lie in $U$. Joining $x_a$ to $y_a$ within
	$\{h=a\}\subset U$ gives a path from $x$ to $y$ in $U$.
	So $U$ is connected.
	
	\smallskip\noindent
	\textit{The existence of one point where $D^2h>0$.}
	Fix $z\notin\overline\Omega$. Choose $\epsilon>0$ such that
	\[
	\epsilon\max_{x\in\overline\Omega}|x-z|^2
	<-\min_\Omega h.
	\]
	Since $h=0$ on $\partial\Omega$,
	\[
	h(x)-\epsilon|x-z|^2>\min_\Omega h
	\qquad(x\in\partial\Omega),
	\]
	and
	\[
	h(x_*)-\epsilon|x_*-z|^2 = \min_\Omega h -\epsilon|x_*-z|^2 \le\min_\Omega h.
	\]
	Here $x_*\in\Omega$ is a minimizer.
	Therefore $h-\epsilon|\cdot-z|^2$ attains its minimum
	at some $x_\epsilon\in\Omega$.
	The first-order condition gives
	\[
	Dh(x_\epsilon)=2\epsilon(x_\epsilon-z)\ne0,
	\]
	because $z\notin\overline\Omega$. Hence  $h$ is smooth near $x_\epsilon$. The second-order condition now yields
	\[
	D^2h(x_\epsilon)-2\epsilon I_n\ge0.
	\]
	Thus $D^2h(x_\epsilon) > 0$ has rank $n$.
	Since $U$ is connected and $D^2h$ has locally constant rank,
	its rank equals $n$ throughout $U$.
	This proves \eqref{eq:pd}.
	
	\section{Regularity at critical points}\label{sec:critical}
	A.~Li and Y.Y.~Li \cite[Section~7]{LiLi} used a M\"obius transformation
	to make the gradient of a conformal factor vanish at a given point.
	We use the same idea to make the gradient nonzero at a critical
	point of $h$.
	The main step is to prove that the transformed solution is convex.
	For this, we repeat the convex-envelope argument on an interior
	sublevel set, using the positive definiteness of $D^2h$ near
	its boundary from \eqref{eq:pd}.
	Proposition~\ref{prop:interior} then gives local smoothness.
	\begin{proof}[Proof of Theorem~\ref{thm:main}]
		By Proposition~\ref{prop:interior} and \eqref{eq:pd}, $h$ is
		smooth and $D^2h>0$ in $\{ Dh\ne0 \}$. Fix an arbitrary critical point of $h$ and translate it
		to the origin.
		
		\smallskip\noindent
		\textit{Step 1. A conformal change with $Dh_t(0)\ne0$.}
		Choose $\min_\Omega h<a<0$ and set $W:=\{h<a\}$.
		By Section~\ref{sec:convexity}, $h$ is convex, and
		Proposition~\ref{prop:interior} gives $h\in C^1(\Omega)$.
		Hence its critical points are precisely its minimizers.  By \eqref{eq:h-boundary},
		\[
		\{Dh=0\}\Subset W\Subset\Omega,
		\qquad
		\partial W=\{h=a\}\subset\{Dh\ne0\}.
		\]
		Thus $W$ is convex, and $h$ is smooth with $D^2h>0$ in a
		neighborhood of $\partial W$.
		
		Let $J(x):=x/|x|^2$ denote inversion with respect to the unit sphere and
		let $e_1:=(1,0,\ldots,0)$. For any $t \in \mathbb R$, we define the
		M\"obius map $T_t$ by applying $J$, translating by $-te_1$,
		and applying $J$ again. Thus
		\begin{align}
			\omega_t(x)&:=1-2tx_1+t^2|x|^2, \label{eq:mobius1}\\
			T_t(x)&:=J\bigl(J(x)-te_1\bigr)
			=\frac{x-t|x|^2e_1}{\omega_t(x)}, \label{eq:mobius2}\\
			h_t(x)&:=\omega_t(x)\,h(T_t(x)).\label{eq:mobius3}
		\end{align}
		We write $y:=T_t(x)$ for the image of $x$ under this map;
		thus $h_t(x)=\omega_t(x)h(y)$.
		Although the inversion $J$ is not defined at the origin, the
		formula in \eqref{eq:mobius2} extends $T_t$ smoothly across the origin,
		since $ \omega_t(0) = 1$. In particular,
		\begin{align}\label{12041652}
			T_t(0)=0, \qquad DT_t(0)=I_n.
		\end{align}
		Since $|DJ(x)v|=|x|^{-2}|v|$ and translations preserve length,
		the two inversions in \eqref{eq:mobius2} give, for
		$x\ne0$ with $\omega_t(x)>0$,
		\[
		|DT_t(x)v|
		=\frac{|v|}{|x|^2|J(x)-te_1|^2}
		=\frac{|v|}{\omega_t(x)},
		\]
		where the last equality follows from \eqref{eq:mobius1}.
		The identity also holds at $x=0$ by continuity. Hence
		\begin{align}\label{12041643}
			T_t^*|dy|^2=\omega_t(x)^{-2}|dx|^2.
		\end{align}
		
		At $t=0$, we have $\omega_0=1$, $T_0=\mathrm{id}$ and $h_0=h$.
		Moreover,
		\[
		T_t\circ T_{-t}=T_{-t}\circ T_t=\mathrm{id}.
		\]
		Thus $T_t$ is a smooth diffeomorphism onto its image,
		with inverse $T_{-t}$.
		Note that $\omega_t\to1$ and $T_t\to\mathrm{id}$ locally uniformly
		as $t\to0$. So for all sufficiently small $|t|$, the map $T_t$
		is defined on a neighborhood of $\overline W$, with
		$\omega_t>0$ there and $T_t(\overline W)\subset\Omega$.
		Consequently, $h_t$ is $C^1$ and negative on a neighborhood
		of $\overline W$.
		Moreover, 
		
		\[
		T_t^*\bigl(h(y)^{-2}|dy|^2\bigr)
		=h(T_t(x))^{-2}\omega_t(x)^{-2}|dx|^2
		=h_t(x)^{-2}|dx|^2.
		\]
		Let $\phi$ be a lower test of $h_t$ from below at $x\in W$, and set
		\[
		y:=T_t(x),\qquad
		\psi:=\left(\frac{\phi}{\omega_t}\right)\circ T_t^{-1}.
		\]
		Then
		\[
		\psi(T_tz)=\frac{\phi(z)}{\omega_t(z)}
		\le \frac{h_t(z)}{\omega_t(z)}
		=h(T_tz),\qquad \psi(T_tx)=h(T_tx).
		\]
		So  $\psi$ is a lower test of $h$ at $y$. Moreover, since $\phi=\omega_t \cdot (\psi\circ T_t)$, using \eqref{12041643} we obtain
		\begin{align}\label{12041644}
			T_t^*\bigl(\psi(y)^{-2}|dy|^2\bigr)
			=\phi(x)^{-2}|dx|^2.
		\end{align}
		So $T_t$ is an isometry between the
		two test metrics. Their Schouten endomorphisms $-g^{-1}A_g$
		are conjugate under $DT_t(x)$. More precisely,
		\[
		\begin{aligned}
			&DT_t(x)\left(\tfrac12|D_x\phi|^2I_n-\phi D_x^2\phi\right)(x)  \bigl(DT_t(x)\bigr)^{-1}\\
			&\qquad=
			\left(\tfrac12|D_y\psi|^2I_n-\psi D_y^2\psi\right)(y).
		\end{aligned}
		\]
		Thus the two matrices have the same eigenvalues.  Since $F_0$ depends
		only on these eigenvalues, \eqref{env:lower-test} for $\psi$ gives
		\[
		F_0\!\left(\tfrac12|D_x\phi|^2I_n-\phi D_x^2\phi\right)(x)
		=
		F_0\!\left(\tfrac12|D_y\psi|^2I_n-\psi D_y^2\psi\right)(y)
		\le \mathcal S_k.
		\]
		The same argument gives the reverse inequality for upper tests.
		Hence $h_t$ satisfies the interior equation in the viscosity
		sense on $W$.
		
		By \eqref{eq:mobius1}, $\omega_t(0)=1$ and $D\omega_t(0)=-2te_1$.
		By \eqref{eq:mobius3} and \eqref{12041652}, we obtain
		\begin{align}\label{eq:gradient}
			D_xh_t(0)
			=h(0)D_x\omega_t(0)+D_yh(0)
			=-2t h(0)e_1\ne0
			\qquad(t\ne0).
		\end{align}
		To apply Proposition~\ref{prop:interior} to $h_t$, it remains
		to prove that $h_t$ is convex on $W$.
		
		\smallskip\noindent
		\textit{Step 2. Strict support by the boundary tangent planes.}
		Define
		\begin{align}
			W_r := \{x \in \Omega:  \text{ dist } (x, \partial W) \le r \}.
		\end{align}
		Since $\partial W\Subset\{Dh\ne0\}$, there exists small $r>0$, such that $W_r \Subset\{Dh\ne0\}$. So we have $h_t\to h$
		in $C^2(W_r)$  and in $C^1(W \cup W_r)$, as $t$ tends to $0$. Thus when $t$ is small enough, 
		$D^2h_t>0$ in $W_r$. 
		For $q\in\partial W$, write
		\[
		L_{t,q}(z):=h_t(q)+Dh_t(q)\cdot(z-q).
		\]
		We claim that, for all sufficiently small $|t|$,
		\begin{align}\label{eq:boundary-support}
			L_{t,q}(z)<h_t(z)
			\qquad(q\in\partial W,\ z\in\overline W\setminus\{q\}).
		\end{align}

		If $0<|z-q|<r$, Taylor's formula gives
		\[
		h_t(z)-L_{t,q}(z)
		=\int_0^1(1-s)(z-q)^T
		D^2h_t(q+s(z-q))(z-q)\,ds>0.
		\]
		Now suppose $|z-q|\ge r$. Set $q_s:=(1-s)q+sz$ and choose
		$s\in(0,1)$ small enough that $|q_s-q|<r$. By \eqref{eq:pd}, $D^2h>0$ near $q$. Hence, for sufficiently
		small $s>0$, $h$ is strictly convex along $[q,q_s]$, and
		\[
		h(q_s)>h(q)+Dh(q)\cdot(q_s-q)=L_{0,q}(q_s).
		\] Since $h$
		is convex, $L_{0,q}$ is affine, and $h(q)=L_{0,q}(q)$, we have
		\[
		\begin{aligned}
			0<h(q_s)-L_{0,q}(q_s)
			&\le (1-s)\bigl(h(q)-L_{0,q}(q)\bigr)
			+s\bigl(h(z)-L_{0,q}(z)\bigr)\\
			&=s\bigl(h(z)-L_{0,q}(z)\bigr).
		\end{aligned}
		\]
		Thus $h(z)-L_{0,q}(z)>0$. By continuity, this difference has
		a positive minimum over the compact set
		\[
		\{(q,z)\in\partial W\times\overline W:|z-q|\ge r\}.
		\]
		Since $h_t\to h$ in $C^1(\overline W)$, the differences
		$h_t(z)-L_{t,q}(z)$ converge uniformly on this set to
		$h(z)-L_{0,q}(z)$. Hence \eqref{eq:boundary-support} holds also for $|z-q|\ge r$
		when $|t|$ is sufficiently small.
		Fix a nonzero $t$ sufficiently close to $0$ for the rest
		of the proof.
		
		\smallskip\noindent
		\textit{Step 3. Convexity of $h_t$ on $W$.}
		Let $H_t$ be the lower convex envelope of $h_t$ on $\overline W$.
		For each $q\in\partial W$, \eqref{eq:boundary-support} gives
		\begin{align}\label{12041744}
			L_{t,q}\le H_t\le h_t\quad\text{on }\overline W,
			\qquad L_{t,q}(q)=h_t(q).
		\end{align}
		Letting $z\to q$ in \eqref{12041744} gives continuity of $H_t$ at $q$
		and $H_t(q)=h_t(q)$. Thus $H_t=h_t$ on $\partial W$ and 
		$H_t\in C(\overline W)$.
		
		Since $h_t<0$ on $\partial W$, to apply
		Lemma~\ref{lem:envelope} we must show that the vertices in
		\eqref{env:combination} lie in $W$. Fix $x\in W$ and take
		a minimizing representation
		\[
		x=\sum_i\alpha_i x_i,\qquad
		H_t(x)=\sum_i\alpha_i h_t(x_i).
		\]
		An affine support $\ell$ of $H_t$ at $x$ satisfies
		$\ell\le H_t\le h_t$ and $\ell(x_i)=h_t(x_i)$ at every vertex,
		as shown after \eqref{env:combination}.
		
		Suppose one vertex is $q\in\partial W$. Since $x=\sum_i\alpha_i x_i\in W$ and $q\in\partial W$,
		at least one vertex $\bar q \in \overline W$ differs from $q$. The function $h_t-\ell$ has a minimum at $q$
		along $[q, \bar q]$. Its one-sided derivative at $q$ gives
		\[
		\ell(\bar q)-\ell(q) = D\ell\cdot(\bar q-q)\le Dh_t(q)\cdot(\bar q-q).
		\]
		Since $\ell$ touches $h_t$ at both $q$ and $\bar q$, it follows
		from \eqref{eq:boundary-support} that
		\[
		h_t(\bar q)-h_t(q)
		=\ell(\bar q)-\ell(q)
		\le Dh_t(q)\cdot(\bar q -q)
		<h_t(\bar q)-h_t(q),
		\]
		a contradiction. Hence every vertex lies in $W$.

		As in Step~3 of Section~\ref{sec:convexity}, we apply
		Lemma~\ref{lem:envelope} and the comparison principle
		\cite[Proposition~2.2]{GLN}. Since $H_t,h_t<0$ on $\overline W$
		and $H_t=h_t$ on $\partial W$, comparison gives
		$h_t\le H_t$ in $W$. Together with $H_t\le h_t$, this proves
		that $H_t=h_t$ is convex.
		
		\smallskip\noindent
		\textit{Step 4. Smoothness and positive definiteness at the
			critical point.}
		By Step~3, $h_t$ is a convex viscosity solution on $W$.
		Since $h_t$ is $C^1$ and $D_xh_t(0)\ne0$ by
		\eqref{eq:gradient}, its gradient remains nonzero near $0$.
		Proposition~\ref{prop:interior} therefore gives smoothness
		of $h_t$ there.  By \eqref{eq:mobius3}, we obtain
		\[
		h(y)=\frac{h_t(T_t^{-1}(y))}
		{\omega_t(T_t^{-1}(y))}.
		\]
		Thus $h$ and $u=(-h)^{-(n-2)/2}$ are smooth near $0$.
		
		We may now differentiate \eqref{eq:mobius3} twice at $0$.
		By \eqref{eq:mobius1}, $D^2\omega_t(0)=2t^2I_n$. Since $Dh(0)=0$
		and $DT_t(0)=I_n$, the convexity of $h_t$ gives
		\begin{align}\label{eq:critical-hessian}
			0\le D_x^2h_t(0)
			=D_y^2h(0)+2t^2h(0)I_n.
		\end{align}
		As $h(0)<0$, it follows that
		\[
		D_y^2h(0)\ge-2t^2h(0)I_n>0.
		\]
		
		The critical point was arbitrary. Together with
		Proposition~\ref{prop:interior} and \eqref{eq:pd}, this proves
		that $h,u\in C^\infty(\Omega)$ and $D^2h>0$ throughout $\Omega$.
		In particular, $h$ has a unique minimum, which is its only
		critical point and is nondegenerate.
	\end{proof}
	
	\section*{Use of artificial intelligence}
	OpenAI Codex (GPT-6) assisted with the convex-envelope argument. And the author alone completed the
	application of the constant rank theorem, and the proof at critical
	points by a conformal change on an interior sublevel set. The AI also
	assisted with reference checks and the drafting and revision of the
	English text. The author checked the proofs and references and takes full responsibility for the manuscript.

\end{document}